\documentclass[10pt,a4paper]{article}
\usepackage{fontspec}
\usepackage{polyglossia}
\setdefaultlanguage{english}
\setotherlanguage{russian}
\usepackage{amsmath,amssymb,amsthm,mathtools,mathrsfs}
\usepackage{geometry,microtype,booktabs,enumitem,titlesec,hyperref,graphicx}
\hypersetup{colorlinks=true,linkcolor=black,citecolor=black,urlcolor=blue}
\titleformat{\section}[hang]{\normalfont\fontsize{12pt}{14.4pt}\selectfont\bfseries}{\thesection.}{0.65em}{}
\titlespacing*{\section}{0pt}{2.4ex plus .6ex minus .2ex}{1ex plus .2ex}
\titleformat{\subsection}[hang]{\normalfont\fontsize{11pt}{13.2pt}\selectfont\bfseries}{\thesubsection.}{0.65em}{}
\titlespacing*{\subsection}{0pt}{1.7ex plus .4ex minus .15ex}{.7ex plus .15ex}
\titleformat{\subsubsection}[hang]{\normalfont\fontsize{11pt}{13.2pt}\selectfont\itshape}{\thesubsubsection.}{0.65em}{}
\titlespacing*{\subsubsection}{0pt}{1.3ex plus .3ex minus .1ex}{.5ex plus .15ex}
\newtheorem{theorem}{Theorem}[section]
\newtheorem{lemma}{Lemma}[section]
\newtheorem{proposition}[theorem]{Proposition}

\theoremstyle{remark}\newtheorem{remark}[theorem]{Remark}
\newcommand{\Sp}{\operatorname{Sp}}
\newcommand{\Sym}{\operatorname{Sym}}

\newcommand{\tr}{\operatorname{tr}}
\newcommand{\diag}{\operatorname{diag}}
\newcommand{\MR}{M_R}
\newcommand{\one}{\mathbf1}
\newcommand{\D}{\Delta}
\newcommand{\C}{\mathbb C}
\newcommand{\R}{\mathbb R}
\newcommand{\E}{\mathcal E}
\newcommand{\F}{\mathcal F}

\begin{document}
\begin{center}
{\Large\bfseries Poisson Structures on Spaces of Electrical Networks\\[2pt]
 and Grove Generating Functions}\par
\vspace{9pt}
{\normalsize\bfseries
Ekaterina G. Markina\footnotemark[1]\,\textsuperscript{1}\qquad
Dmitry V. Talalaev\footnotemark[2]\,\textsuperscript{1,2}}\par
\vspace{6pt}
{\small
\textsuperscript{1} Lomonosov Moscow State University, Faculty of Mechanics and Mathematics,\\
Moscow, Russia\\[2pt]
\textsuperscript{2} Demidov Yaroslavl State University,\\
Yaroslavl, Russia\par}
\end{center}
\footnotetext[1]{\texttt{ekaterina.markina@math.msu.ru}}
\footnotetext[2]{\texttt{dtalalaev@yandex.ru}}
\vspace{4pt}
\begin{abstract}
We compare the Sklyanin bracket on the symplectic group, realized on reduced boundary-measurement matrices of electrical networks on the standard graph with an odd number of boundary vertices, with the quadratic reflection-equation (RE) bracket on the corresponding space of response matrices $\MR$. The correspondence is constructed by means of a canonical transformation arising from a natural polarization of the space of boundary potentials.

We also show that the rational Casimirs of the Sklyanin bracket on the symplectic group admit concise expressions in terms of generating functions of spanning groves realizing a distinguished class of noncrossing partitions of the boundary vertices.

For an even number of boundary vertices the symplectic Sklyanin realization considered here is unavailable, whereas the RE bracket on response matrices retains a geometric and combinatorial interpretation. We formulate a separate theorem describing this RE bracket, its central functions, and its generic rank entirely in terms of the response matrix.
\end{abstract}

\tableofcontents

\clearpage
\phantomsection
\addcontentsline{toc}{section}{Introduction}
\section*{Introduction}
Constructing natural Poisson structures on spaces that arise independently of Hamiltonian formalism is an important problem in modern geometry and mathematical physics. Boundary-equivalence classes of circular planar electrical networks are described by their symmetric response matrices with zero row sums. On the other hand, the standard parametrization of such networks leads to a group-valued boundary-measurement matrix and to the positive part of a symplectic group \cite{GT,LamPylyavskyy,GK,Survey}.

The Poisson geometry of directed networks was studied by Gekhtman, Shapiro, and Vainshtein~\cite{GSV}; extensions to other classical groups appear in~\cite{Izosimov}. Related ideas for periodic networks and dimers are developed in~\cite{GoncharovKenyon,George}, while the cluster-algebraic aspects of circular response matrices are studied in~\cite{BGK}. Here we compare the group-theoretic Sklyanin bracket with the quadratic reflection-equation (RE) bracket on symmetric bilinear forms \cite{ChekhovMazzocco}, and transfer the latter to the space of response matrices.

The main results are: (i) an identification of the two Poisson descriptions for an odd number of boundary vertices; (ii) formulas for rational Casimirs in terms of group and electrical minors and spanning groves; and (iii) an intrinsic description of the center and generic rank of the RE bracket for an even number of boundary vertices.

\section{Boundary-Measurement Matrices and Natural Polarization}

Let $\Gamma$ be a connected network in a disk with $n$ boundary vertices numbered in cyclic order. Partitioning the Kirchhoff matrix into boundary and interior blocks, define the \emph{response matrix}
\begin{equation}\label{eq:R}
\MR=\mathscr L_{BB}-\mathscr L_{BI}\mathscr L_{II}^{-1}\mathscr L_{IB},
\qquad \MR^T=\MR,\quad \MR\one=0.
\end{equation}
Its independent coordinates $q_{ab}=-(\MR)_{ab}$, $a<b$, are called effective conductances. The space of boundary currents and its dual space of potentials are
\[
V_0=\{v\in\C^n:\one^Tv=0\},\qquad
V=\C^n/\langle\one\rangle,\qquad
\langle[u],v\rangle=u^Tv.
\]
Throughout, $d=n-1$.

For odd $n=2m+1$, fix the basis $d_i=e_i-e_{i+1}$, $1\le i\le2m$, and its \emph{positive electrical normalization}
\begin{equation}\label{eq:positivebasis}
\E_+=(\varepsilon_1d_1,\ldots,\varepsilon_{2m}d_{2m}),\qquad
\varepsilon_i=(-1)^{\lfloor(i-1)/2\rfloor}.
\end{equation}
Define a second, canonical symplectic basis $\F=(f_1,\ldots,f_{2m})$ by
\begin{equation}\label{eq:F}
 f_k=(-1)^k\sum_{j=1}^k d_{2j-1},\qquad
 f_{m+k}=(-1)^{k+1}d_{2k},\quad 1\le k\le m.
\end{equation}
Let $B_{\rm el}$ denote the \emph{constant change-of-basis matrix}, defined by $\F=\E_+B_{\rm el}$. The matrices of the same linear operator in these two bases are related by conjugation with $B_{\rm el}$. In the basis $\F$ we use the standard symplectic form
\begin{equation}\label{eq:J}
J_0=\begin{pmatrix}0&I_m\\-I_m&0\end{pmatrix}.
\end{equation}
The signs of the symplectic form are consistent with \eqref{eq:positivebasis}--\eqref{eq:F}.

\subsection{Boundary-Measurement Matrix}

For the standard triangular network, boundary measurements are encoded by a product of elementary operators
\begin{equation}\label{eq:MB}
M_B=\prod_{i<j}^{\leftarrow}\phi_{j-i}(t_{ij}),\qquad
\phi_k(t)=I_n+t(-e_k+e_{k+1})(e_k+e_{k+1})^T,
\quad t_{ij}=(-1)^{i+j}\omega_{ij}^{(-1)^{i+j}},
\end{equation}
where $\omega_{ij}>0$ are edge parameters and the product is taken in reverse lexicographic order~\cite{GT}. These operators preserve $V_0$, and the matrix $\widehat M_B$ is uniquely determined by
\begin{equation}\label{eq:restricted}
 M_B\E_+=\E_+\widehat M_B.
\end{equation}
For positive parameters it admits the factorization
\[
\widehat M_B=\prod_{i<j}^{\leftarrow}
\bigl(I_{2m}+a_{ij}(E_{k,k-1}+E_{k,k+1})\bigr),\quad
k=j-i,\quad a_{ij}=\omega_{ij}^{(-1)^k}>0,
\]
where terms with out-of-range indices are omitted. Each factor is a product of two totally nonnegative elementary Jacobi matrices. This explains the connection between the electrical parametrization and total nonnegativity~\cite{LamPylyavskyy,GK}.

\subsection{Geometric Polarization and Symplectic Realization}

\begin{figure}[htbp]
\centering
\includegraphics[width=.37\textwidth]{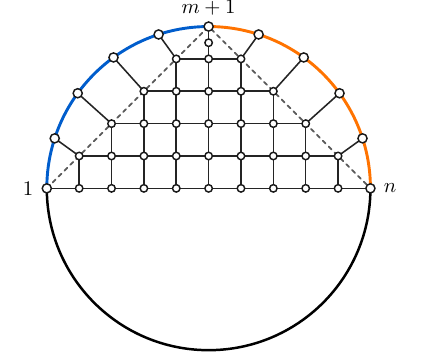}
\caption{The standard triangular graph in a disk. The upper vertex $m+1$ separates the two colored boundary arcs; the circle is cut between vertices $n$ and $1$ along the lower arc.}
\label{fig:triangle}
\end{figure}

The symplectic splitting of the variables in the generating function can be chosen from the geometry of the boundary circle. Cut the circle between vertices $n$ and $1$, and distinguish vertex $m+1$, which divides the resulting chain into two arcs of $m$ edges each. This marking agrees with the standard triangular graph used to construct $M_B$ (Fig.~\ref{fig:triangle}).
On the space $V$ of boundary potentials, consider the increments along these arcs:
\begin{equation}\label{eq:arc-coordinates}
 a_k([u])=u_{n+1-k}-u_{n-k},\qquad
 b_k([u])=u_k-u_{k+1},\qquad 1\le k\le m.
\end{equation}
They do not depend on the representative of $[u]$ and form a linear coordinate system on $V$: together they comprise all consecutive potential differences along the cut boundary chain. Define a skew-symmetric form on $V$ by
\begin{equation}\label{eq:omega-cut}
 \omega_{\mathrm{cut}}(u,v)=\sum_{k=1}^m
 \bigl(a_k(u)b_k(v)-b_k(u)a_k(v)\bigr).
\end{equation}
This form is nondegenerate. The subspaces $V_a=\{[u]:b_k(u)=0\ \forall k\}$ and $V_b=\{[u]:a_k(u)=0\ \forall k\}$ both have dimension $m$, are Lagrangian with respect to $\omega_{\mathrm{cut}}$, and provide the polarization $V=V_a\oplus V_b$.

Define the $n\times2m$ matrix $T$ by its columns
\begin{equation}\label{eq:Todd}
 t_k=(-1)^{k-1}\sum_{j=n-k+1}^n e_j,\qquad
 t_{m+k}=(-1)^{k-1}\sum_{j=1}^k e_j,\quad 1\le k\le m.
\end{equation}
\begin{proposition}[Geometric interpretation of $T$]
\label{prop:polarization}
The columns of $T=(T'\mid T'')$, regarded as classes of potentials, form a Darboux basis of $(V,\omega_{\mathrm{cut}})$. The first $m$ columns span $V_a$, and the last $m$ span $V_b$. Thus the splitting $T=(T'\mid T'')$ corresponds to the Lagrangian polarization determined by the two boundary arcs.
\end{proposition}
\begin{proof}
Set $\sigma_k=(-1)^{k-1}$. The explicit step-function form of the columns gives
\[
 \begin{aligned}
 a_i(t_k)&=\sigma_k\delta_{ik}, &b_i(t_k)&=0,\\
 a_i(t_{m+k})&=0,&b_i(t_{m+k})&=\sigma_k\delta_{ik}.
 \end{aligned}
\]
Substitution into~\eqref{eq:omega-cut} yields $\omega_{\mathrm{cut}}(t_i,t_j)=\omega_{\mathrm{cut}}(t_{m+i},t_{m+j})=0$ and $\omega_{\mathrm{cut}}(t_i,t_{m+j})=\delta_{ij}$. Thus the matrix of $\omega_{\mathrm{cut}}$ in the basis formed by the columns of $T$ equals $J_0$ from~\eqref{eq:J}.
\end{proof}

\begin{remark}
The form $\omega_{\mathrm{cut}}$ depends on the cut in the boundary circle, but not on the network conductances. It is an auxiliary symplectic structure on the potential space $V$, distinct from the canonical form on $V\oplus V^*$ and from the electrical energy form $B_{M_R}$.
\end{remark}

Introduce the matrix of the quadratic generating function
\begin{equation}\label{eq:S}
 S=-T^T\MR T=\begin{pmatrix}X&Y\\Y^T&Z\end{pmatrix},
 \qquad X=X^T,\quad Z=Z^T.
\end{equation}
Let $z=(x',x)^T\in\C^m\oplus\C^m$ and $[u]=[Tz]\in V$. By Proposition~\ref{prop:polarization}, the coordinates $x'$ and $x$ belong to the two Lagrangian summands $V_a$ and $V_b$. The bilinear form $B_{\MR}([u],[v])=u^T\MR v$ and the quadratic form $Q_{\MR}([u])=\tfrac12u^T\MR u$ satisfy
\begin{equation}\label{eq:quad-generating}
 F_S(x',x):=-Q_{\MR}([Tz])=\frac12z^TSz
 =\frac12x'^TXx'+x'^TYx+\frac12x^TZx.
\end{equation}
Thus $F_S$ is a generating function \emph{of the first kind}: it depends on the old and new position coordinates $x,x'\in\R^m$, but not on their conjugate momenta $p,p'$. On each of two copies of $W=\R^m_x\oplus(\R^m)^*_p$, consider the canonical symplectic form $\omega=\sum_{i=1}^m dx_i\wedge dp_i$, represented by $J_0$. Define a linear canonical relation by
\begin{equation}\label{eq:gen-relation}
 dF_S=p'^Tdx'-p^Tdx,
 \qquad\text{that is,}\qquad
 \begin{cases}
 p'=Xx'+Yx,\\
 p=-Y^Tx'-Zx.
 \end{cases}
\end{equation}
This relation is a Lagrangian subspace of $\overline W\oplus W$ (with symplectic form $-\omega\oplus\omega$). Indeed, $d^2F_S=0$ implies that the pullbacks of $\omega$ along the two projections to $W$ agree on this subspace.

\emph{If $\det Y\ne0$}, the second equation in~\eqref{eq:gen-relation} can be solved uniquely for the new coordinates:
\[
 x'=-Y^{-T}(Zx+p),\qquad
 p'=(Y-XY^{-T}Z)x-XY^{-T}p.
\]
Hence the canonical relation becomes the graph of a \emph{linear symplectic transformation}
\begin{equation}\label{eq:g}
\boxed{\quad
 \begin{pmatrix}x'\\p'\end{pmatrix}
 =g(S)\begin{pmatrix}x\\p\end{pmatrix},\qquad
 g(S)=\begin{pmatrix}
 -Y^{-T}Z&-Y^{-T}\\Y-XY^{-T}Z&-XY^{-T}
 \end{pmatrix},\qquad
 g(S)^TJ_0g(S)=J_0.\quad}
\end{equation}
If $\det Y=0$, the same quadratic function still defines a Lagrangian canonical relation, but it is no longer the graph of a uniquely defined map $(x,p)\mapsto(x',p')$. Thus the condition $\det Y\ne0$ concerns the chosen splitting of variables, not the nondegeneracy of the full form $Q_{\MR}$.

Conversely, for $$g=\left(\begin{matrix}A&B\\C&D\end{matrix}\right),$$
$\det B\ne0$, the blocks are recovered as
\begin{equation}\label{eq:inv}
X=DB^{-1},\qquad Y=-B^{-T},\qquad Z=B^{-1}A.
\end{equation}
Thus $\MR\mapsto g(S)$ is a rational identification of the space of response matrices with a large open cell of $\Sp(2m)$ in fixed coordinates.

\begin{lemma}\label{lem:conj}
For the boundary data of a single standard electrical network, the following equality holds on the open set $\det Y\ne0$:
\begin{equation}\label{eq:conj}
\boxed{\qquad
\widehat M_B=B_{\rm el}\,g(-T^T\MR T)\,B_{\rm el}^{-1}.
\qquad}
\end{equation}
Consequently, these two symplectic matrices represent the same operator in the bases $\E_+$ and $\F$.
\end{lemma}
\begin{proof}
Use the Grassmannian representation of boundary data
\[\operatorname{rowspan}(D_n\mid\MR)=
\operatorname{rowspan}\bigl((\sigma_nM_B\mid I_n)D_{2n}\Pi_{2n}\bigr)
\]
from~\cite{GT,Survey}. Here $D_n$ is the cyclic-difference matrix, and $\sigma_n$ is the order-reversal matrix, $(\sigma_n)_{ij}=\delta_{i,n+1-j}$; the factor $\sigma_n M_B$ gives precisely the normalization used in the original Grassmannian identity~\cite{GT}. The operator $D_r$ acts by $(D_r y)_i=y_i-y_{i-1}$, with $y_0=y_r$, and the permutation $\Pi_{2n}$ interlaces coordinates in the order $(U_1,J_1,\ldots,U_n,J_n)$.
After passing to the basis~\eqref{eq:F}, the left-hand side determines the canonical relation $p'=\partial_{x'}F_S$, $p=-\partial_xF_S$, whereas the right-hand side determines the graph of $M_B|_{V_0}$. These describe the same graph subspace. Since $\det Y\ne0$, the corresponding operator is unique; hence $M_B\F=\F g(S)$ and~\eqref{eq:conj}.
To make the coordinate identification explicit, let $h_i=\iota_1+\cdots+\iota_i$ and $h_n=0$. Then $D_nh=\iota$. For $u_{m+1}=0$, the vector $(-h,u)$ belongs to the kernel of $(D_n\mid M_R)$. After applying the permutations $D_{2n}\Pi_{2n}$, the original boundary-data pair is represented in $\mathcal F$ by the input $(x,p)$ and the output $(x',p')$. This follows from the telescoping identities for $\sum_{j=1}^i\iota_j$ and formulas~\eqref{eq:Todd}. Since both matrices determine the same Grassmannian row space, their kernels coincide. Therefore $M_B\mathcal F=\mathcal Fg(S)$, yielding~\eqref{eq:conj}.
\end{proof}

\section{The Sklyanin and RE Brackets}

\subsection{Poisson--Lie Group Structure on Boundary Measurements}

In the canonical basis $\F$, the positive roots of type $C_m$ are $e_i-e_j$, $e_i+e_j$ ($i<j$), and $2e_i$. Let $X_{\pm\alpha}$ be paired root vectors of $\mathfrak{sp}_{2m}$, with conventions $X^L(g)=Xg$ and $X^R(g)=gX$. Fix the normalization
\begin{equation}\label{eq:skl}
\boxed{\quad
\pi_{\mathrm{Sk}}(g)=\sum_{\alpha>0}
\frac{X_\alpha^L\wedge X_{-\alpha}^L
      -X_\alpha^R\wedge X_{-\alpha}^R}
     {\tr(X_\alpha X_{-\alpha})}.
\quad}
\end{equation}
Passing from $g$ to $\widehat M_B$ changes the $r$-matrix by constant conjugation:
\begin{equation}\label{eq:rB}
 r_B=(B_{\rm el}\otimes B_{\rm el})r_{\mathrm{Sk}}
 (B_{\rm el}^{-1}\otimes B_{\rm el}^{-1}),\qquad
 r_{\mathrm{Sk}}=\sum_{\alpha>0}
 \frac{X_\alpha\wedge X_{-\alpha}}{\tr(X_\alpha X_{-\alpha})}.
\end{equation}
This defines the Sklyanin bracket directly on the \emph{reduced boundary-measurement matrix} $\widehat M_B$. 

\subsection{Universal Quadratic RE Bracket}

Now let $n\ge2$ be arbitrary and set $d=n-1$. Choose $T\in\operatorname{Mat}_{n\times d}$ such that $[T\mid\one]$ is invertible, and put $S=-T^T\MR T\in\Sym_d$. Fix an order $\prec$ on $\{1,\dots,d\}$, and define $\epsilon_{ab}=1$ if $a\prec b$, $-1$ if $b\prec a$, and $0$ if $a=b$. On symmetric matrices, set
\begin{equation}\label{eq:cong}
\boxed{\displaystyle
\{S_{ab},S_{cd}\}_{\rm RE}=
\frac12\bigl((\epsilon_{ac}+\epsilon_{bd})S_{ad}S_{bc}
 +(\epsilon_{ad}+\epsilon_{bc})S_{ac}S_{bd}\bigr).}
\end{equation}
Let $V_{ab}(S)=E_{ab}S+SE_{ba}$. This bracket is equivalently given by the bivector
\begin{equation}\label{eq:rewedge}
\boxed{\qquad
\pi_{\rm RE}(S)=\frac12\sum_{a\prec b}V_{ab}(S)\wedge V_{ba}(S).
\qquad}
\end{equation}

\begin{proposition}\label{prop:re}
Formula~\eqref{eq:cong} defines a Poisson bracket for every $d$. On the space $\{\MR=\MR^T:\MR\one=0\}$, the bracket is obtained by transport along the linear isomorphism $\MR\mapsto S$. It is homogeneous quadratic in the entries of the response matrix.
\end{proposition}
\begin{proof}
Consider the standard Sklyanin bracket on $GL(d)$ corresponding to the root order $\prec$, together with the map $h\mapsto hh^T$. Its differential sends left root vector fields to $V_{ab}$. The images of the corresponding two right root fields coincide, so their exterior product vanishes. Using $\tr(E_{ab}E_{ba})=1$ and the chosen normalization gives~\eqref{eq:rewedge}. The Jacobi identity therefore holds on the dense open subset of nonsingular $S$ and, by polynomiality, on all of $\Sym_d$. Expanding~\eqref{eq:rewedge} yields~\eqref{eq:cong}.
\end{proof}

For a coordinate-free description, choose the unique matrix $H$ satisfying $T^TH=I_d$ and $\one^TH=0$, and put
\[
 F_{ab}=HE_{ab}T^T,\qquad
 r_{\rm el}=\frac12\sum_{a\prec b}F_{ab}\wedge F_{ba}.
\]
Since $[F_{ab},F_{cd}]=\delta_{bc}F_{ad}-\delta_{ad}F_{cb}$, this is the $\mathfrak{gl}_d$ root tensor on boundary currents. For $\MR=-HSH^T$, the bracket takes the four-term tensor form
\begin{equation}\label{eq:four}
\begin{split}
\{\MR^{(1)},\MR^{(2)}\}={}&
 r_{\rm el}\MR^{(1)}\MR^{(2)}
 +\MR^{(1)}r_{\rm el}^{t_1}\MR^{(2)}\\
&+\MR^{(2)}r_{\rm el}^{t_2}\MR^{(1)}
 +\MR^{(1)}\MR^{(2)}r_{\rm el}^{t_1t_2},
\end{split}
\end{equation}
where $t_1,t_2$ denote transposition in the respective tensor factors.

\subsection{Identification of the Brackets}

Let $n=2m+1$, take $T$ as in~\eqref{eq:Todd}, and choose the order
\begin{equation}\label{eq:order}
 m\prec m-1\prec\cdots\prec1\prec m+1\prec\cdots\prec2m.
\end{equation}
Reversing the order within the first group of indices is compatible with the two Lagrangian blocks of the basis $\mathcal F$ and fixes the Borel subalgebra relative to which the root bivector is written. In this order, opposite corner minors become natural semi-invariants.
Associate to a symplectic element
$$g=\left(\begin{matrix}A&B\\C&D\end{matrix}\right)$$
with $\det B\ne0$ the symmetric matrix
\begin{equation}\label{eq:Sofg}
\mathcal S(g)=\begin{pmatrix}
 DB^{-1}&-B^{-T}\\-B^{-1}&B^{-1}A
\end{pmatrix}.
\end{equation}
By~\eqref{eq:inv}--\eqref{eq:S}, we have $\mathcal S(g(-T^T\MR T))=-T^T\MR T$.

\begin{lemma}[Root identity]\label{lem:root}
With the normalization~\eqref{eq:skl} and order~\eqref{eq:order},
\[
\boxed{\quad\mathcal S_*\pi_{\rm Sk}=\pi_{\rm RE}.\quad}
\]
\end{lemma}
\begin{proof}
Write $S=\mathcal S(g)=\left(\begin{smallmatrix}P&Q\\Q^T&W\end{smallmatrix}\right)$. For $i\ne j$ and $K=K^T$, use the root vectors
\[
X_{ij}=\begin{pmatrix}E_{ij}&0\\0&-E_{ji}\end{pmatrix},\qquad
X_K^+=\begin{pmatrix}0&K\\0&0\end{pmatrix},\qquad
X_K^-=\begin{pmatrix}0&0\\K&0\end{pmatrix}.
\]
Let $M_K=\diag(K,0)$ and $N_K=\diag(0,K)$. Differentiating the three blocks $P=DB^{-1}$, $Q=-B^{-T}$, and $W=B^{-1}A$ gives
\begin{align*}
 d\mathcal S(X_{ij}g)&=-V_{ji},&
 d\mathcal S(gX_{ij})&=V_{m+j,m+i},\\
 d\mathcal S(X_K^+g)&=-SM_KS,&
 d\mathcal S(gX_K^+)&=-SN_KS,\\
 d\mathcal S(X_K^-g)&=M_K,&
 d\mathcal S(gX_K^-)&=N_K.
\end{align*}
The identity $C-PA=Q$, which follows from the symplecticity of $g$, is essential in this differentiation. The root pairs $e_i-e_j$ contribute
\[
\frac12\sum_{i<j}\bigl(V_{ji}\wedge V_{ij}
 +V_{m+i,m+j}\wedge V_{m+j,m+i}\bigr).
\]
It remains to consider the mixed contribution corresponding to roots $e_i+e_j$ and $2e_i$. For the orthogonal basis $\mathcal K=\{E_{ii}\}\cup\{E_{ij}+E_{ji}:i<j\}$ of $\Sym_m$, this contribution is
\begin{equation}\label{eq:mixed}
\Pi_{\rm mix}=\sum_{K\in\mathcal K}
\frac{-SM_KS\wedge M_K+SN_KS\wedge N_K}{\tr(K^2)}.
\end{equation}
Using only the completeness identity
\begin{equation}\label{eq:complete}
\sum_{K\in\mathcal K}
\frac{\tr(HK)\tr(JK)}{\tr(K^2)}=\tr(HJ),\quad H,J\in\Sym_m,
\end{equation}
we obtain, for $f_H(S)=\tr(HS)$ and $f_J(S)=\tr(JS)$,
\[
\Pi_{\rm mix}(df_H,df_J)=
2\tr\bigl((SH)_{21}(SJ)_{12}-(SJ)_{21}(SH)_{12}\bigr).
\]
At the same time, $\tr(HV_{ab})=2(SH)_{ba}$; hence the last expression is the contraction of the bivector $\frac12\sum_{i,j=1}^m V_{i,m+j}\wedge V_{m+j,i}$. These are exactly the mixed terms of~\eqref{eq:rewedge}. Since linear functions $f_H$ span the cotangent spaces, the required equality of bivectors follows.
\end{proof}

\begin{theorem}[Identification of the brackets]\label{thm:ident}
For $n=2m+1$ with order~\eqref{eq:order}, the maps $\MR\mapsto g(-T^T\MR T)$ and $\MR\mapsto\widehat M_B$ are Poisson:
\begin{equation}\label{eq:ident}
\boxed{\quad
 g_*\pi_{\rm RE}=\pi_{\rm Sk},\qquad
 (\widehat M_B)_*\pi_{\rm RE}=\pi_{\rm Sk}^{r_B}.
\quad}
\end{equation}
On their common domain of definition, these structures have generic rank $2m^2$.
\end{theorem}
\begin{proof}
The map $\MR\mapsto S=-T^T\MR T$ is a linear isomorphism, whereas $S\mapsto g(S)$ and~\eqref{eq:Sofg} are mutually inverse rational maps. By Lemma~\ref{lem:root}, their differentials transport the bivectors into one another. For $\widehat M_B$, apply the constant conjugation~\eqref{eq:conj}, simultaneously conjugating the $r$-matrix as in~\eqref{eq:rB}. The generic rank follows from the description of symplectic leaves in~\cite{KZ} (or from the generic rank of the RE bracket for $d=2m$).
\end{proof}

\section{Rational Casimirs and Grove Generating Functions}

\subsection{Casimirs of the Sklyanin Bracket}

For $g\in\Sp(2m,J_0)$, set
\begin{equation}\label{eq:K}
\boxed{\qquad
K_k(g)=\frac{\det g_{[1,k],[m+1,m+k]}}
                {\det g_{[m+1,m+k],[1,k]}},\quad1\le k\le m.
\qquad}
\end{equation}
In the reordered basis $\F P$, where $P=\diag(I_m,-J_m)$ and $G=PgP^{-1}$, these become ratios of opposite corner minors:
\begin{equation}\label{eq:Kopp}
K_k(G)=\frac{\det G_{[1,k],[2m-k+1,2m]}}
                  {\det G_{[2m-k+1,2m],[1,k]}}.
\end{equation}
In the basis $\E_+$, the same functions are expressed through $\widehat M_B$ by substituting $g=B_{\rm el}^{-1}\widehat M_BB_{\rm el}$ into~\eqref{eq:K}.

\begin{proposition}\label{prop:kz}
The functions $K_1,\dots,K_m$ are functionally independent rational Casimirs of the Sklyanin bracket. Its generic rank is $2m^2$.
\end{proposition}
\begin{proof}
By the description of symplectic leaves of the open double Bruhat cell in Theorem~2.3 and Example~2.9 of Kogan--Zelevinsky~\cite{KZ}, ratios of opposite generalized minors are central. The Weyl group of type $C_m$ consists of permutations of $e_1,\ldots,e_m$ with independent sign changes. The transformation $e_i\mapsto-e_i$ sends every positive root to a negative root and therefore equals the longest element $w_0$. In particular, $w_0(\varpi_k)=-\varpi_k$ for all fundamental weights $\varpi_k$. According to~\cite{KZ}, the corresponding ratios of opposite generalized minors are Casimirs; in the chosen basis they are written as~\eqref{eq:Kopp}, up to constant signs. By Proposition~2.4 of~\cite{KZ}, a generic symplectic leaf has dimension $2\ell(w_0)=2m^2$. This gives $m$ independent rational central functions.
\end{proof}

To express $K_k$ solely in terms of $\MR$, define, for $1\le k\le m$, the index sets and determinants
\begin{equation}\label{eq:IJ}
I_k=[1,m]\cup[n-k+1,n],\qquad
J_k=[1,k]\cup[m+2,n],\qquad
D_k(\MR)=\det(\MR)_{I_k,J_k}.
\end{equation}
For $k<m$, put
\begin{equation}\label{eq:N}
N_k(\MR)=\sum_{i=1}^{k+1}\sum_{j=n-k}^{n}
\det(\MR)_{\{i\}\cup[k+2,m],\,[m+2,n-k-1]\cup\{j\}},
\end{equation}
and set $N_m=1$ for $k=m$; empty index ranges are omitted.

\begin{theorem}[Casimirs in two realizations]\label{thm:odd}
For $n=2m+1$, the following identities of rational functions hold:
\begin{equation}\label{eq:mainratio}
\boxed{\qquad
 K_k(B_{\rm el}^{-1}\widehat M_BB_{\rm el})
 =K_k(g(-T^T\MR T))
 =\frac{N_k(\MR)}{D_k(\MR)},\quad1\le k\le m.
\qquad}
\end{equation}
All these functions are Casimirs of the RE bracket on response matrices and of the Sklyanin bracket on boundary measurements.
\end{theorem}
\begin{proof}
The first equality follows from~\eqref{eq:conj}, and centrality from Theorem~\ref{thm:ident} and Proposition~\ref{prop:kz}. To establish the second equality, use the intermediate factorization $G=L^{-1}U$ in electrical coordinates~\cite{GT}:
\begin{align*}
L_{it}&=(-1)^{i+t-1}\sum_{j=n-t+1}^n(\MR)_{ij},&
U_{it}&=(-1)^{i+t}\sum_{j=1}^t(\MR)_{ij},\\
L_{i,m+s}&=\delta_{i,m+s}+\delta_{i,m+s+1},&
U_{i,m+s}&=\delta_{i,m+1-s}+\delta_{i,m+2-s},
\end{align*}
where $1\le i\le2m$ and $1\le t,s\le m$. For $P=\diag(I_m,-J_m)$ and $S=-T^T\MR T$, put $\mathscr C=[-L_2J_m\mid-U_2J_m]$, where $L=[L_1\mid L_2]$ and $U=[U_1\mid U_2]$. The constant second blocks make $\mathscr C$ invertible, while subtraction of consecutive cumulative sums, using $\MR\one=0$, gives $\mathscr C S=[-L_1\mid U_1]$. Consequently,
$\mathscr C^{-1}LP=\left(\begin{smallmatrix}-X&I_m\\-Y^T&0\end{smallmatrix}\right)$,
$\mathscr C^{-1}UP=\left(\begin{smallmatrix}Y&0\\Z&I_m\end{smallmatrix}\right)$,
so $G=Pg(S)P^{-1}$.

For any invertible $L$ with $G=L^{-1}U$, the generalized Cramer rule expresses corner minors of $G$ through the mixed determinants
\begin{equation}\label{eq:W}
W_k^+=[L_{\cdot,[k+1,2m]}\mid U_{\cdot,[2m-k+1,2m]}],\quad
W_k^-=[L_{\cdot,[1,2m-k]}\mid U_{\cdot,[1,k]}].
\end{equation}
More precisely,
\[
\D_{[1,k],[2m-k+1,2m]}(G)
=(-1)^{k(2m-k)}\frac{\det W_k^+}{\det L},\quad
\D_{[2m-k+1,2m],[1,k]}(G)=\frac{\det W_k^-}{\det L}.
\]
The following lemma provides the remaining determinantal reduction.
\begin{lemma}[Elimination of constant columns]\label{lem:cramer-reduction}
For the matrices $L,U$ above and $1\le k\le m$, we have
\begin{equation}\label{eq:laplace}
\det W_k^+=(-1)^{m(m+1)/2+k(m-1)}N_k,\qquad
\det W_k^-=(-1)^{m(m+1)/2+km}D_k.
\end{equation}
\end{lemma}
\begin{proof}
The second blocks $L_2,U_2$ contain constant chains $e_a+e_{a+1}$, whereas the first blocks consist of cumulative sums of columns of $M_R$. Subtracting consecutive cumulative sums isolates individual columns of $M_R$ without changing the determinant. Expand the mixed determinants $W_k^\pm$ along the chains of constant columns. For $W_k^-$, precisely the rows $I_k$ and columns $J_k$ remain, giving $D_k$. For $W_k^+$, summing over the remaining free index yields rows $\{i\}\cup[k+2,m]$ and columns $[m+2,n-k-1]\cup\{j\}$, with $1\le i\le k+1$ and $n-k\le j\le n$. Finally, use the zero row and column sums of $M_R$ to eliminate the last cumulative sum. The parity of the number of row and column permutations needed to restore increasing order is $m(m+1)/2+k(m-1)$ and $m(m+1)/2+km$, respectively. This proves~\eqref{eq:laplace}; empty blocks and $k=m$ are treated by the same conventions.
\end{proof}
Since
$k(2m-k)+k(m-1)-km\equiv0\pmod2$,
all signs cancel in the ratio of opposite minors, proving~\eqref{eq:mainratio}.
\end{proof}

\subsection{Interpretation in Terms of Spanning Groves}

For a noncrossing partition $\pi$ of the boundary vertices, let $L_\pi$ denote the sum of weights of all spanning groves realizing $\pi$, and set
$L_{\rm unc}=L_{1|2|\cdots|n}$,
$L_{\rm tree}=L_{12\cdots n}$.
For $1\le k<m$, define
\[
A_k=[1,k+1],\qquad B_k=[n-k,n],\qquad
\mathcal P_k=\{\{s,n+1-s\}:s=k+2,\ldots,m\}.
\]
Let $\sigma_{k;i,j}$ denote the partition consisting of the pair $\{i,j\}$, all pairs in $\mathcal P_k$, and singleton blocks for the remaining vertices. Let $\rho_k$ consist of the block $A_k\cup B_k$, the singleton block $\{m+1\}$, and the pairs in $\mathcal P_k$.

\begin{figure}[htbp]
\centering\includegraphics[width=.81\textwidth]{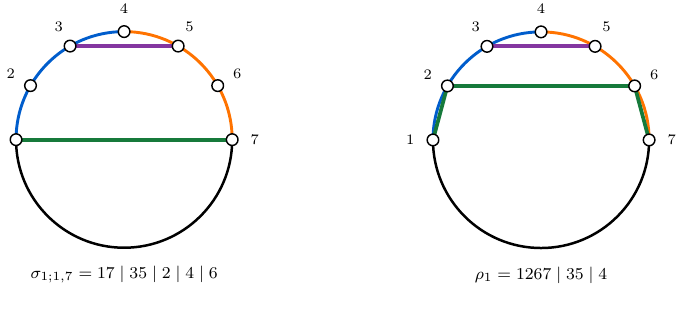}
\caption{Numerator and denominator of the grove formula for $n=7$, $k=1$. Chords indicate membership of boundary vertices in the same component.}\label{fig:groves}
\end{figure}

\begin{figure}[htbp]
\centering\includegraphics[width=.8\textwidth]{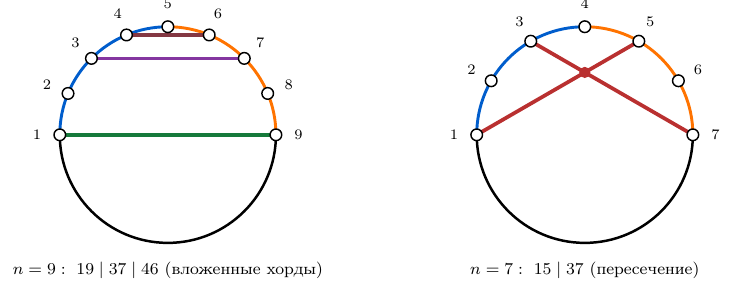}
\caption{Nested noncrossing pairs (left) and an alternating pairing (right), which cannot belong to distinct components of a planar spanning grove.}\label{fig:chords}
\end{figure}

Figure~\ref{fig:groves} shows two representative partitions for $n=7$; Fig.~\ref{fig:chords} compares an admissible nesting of chords with a crossing connection.

\begin{lemma}[Planar matching of partitions]\label{lem:noncrossing}
Suppose the boundary vertices of the network lie in cyclic order. Two distinct components of a spanning grove cannot contain pairs $a,c$ and $b,d$, respectively, if their endpoints alternate as $a,b,c,d$ around the circle. In the Chaiken expansions of the minors $N_k$ and $D_k$, this restriction leaves precisely the partitions $\sigma_{k;i,j}$ and $\rho_k$ defined above; all nonzero terms of each class have the common sign $(-1)^{(m-k)(m-k+1)/2}$.
\end{lemma}
\begin{proof}
Distinct grove components can be represented by nonintersecting paths in the disk. By the Jordan curve theorem, paths joining alternating endpoints would have to intersect, which is impossible for distinct components. In our setting, the fixed pairs $\{s,n+1-s\}$ must be nested, leaving a unique matching pattern with either an additional pair $\{i,j\}$ or the block $A_k\cup B_k$. The sign of each admissible matching in the all-minors expansion is determined by reversing the order of the $r=m-k$ nested pairs. After accounting for the Laplacian-minor sign, this gives $(-1)^{r(r+1)/2}$.
\end{proof}

\begin{theorem}[Grove Casimirs]\label{thm:groves}
For a circular planar network,
\begin{equation}\label{eq:grove}
\boxed{\displaystyle
K_k=\frac{\sum_{i\in A_k}\sum_{j\in B_k}L_{\sigma_{k;i,j}}}
{L_{\rho_k}}\quad (1\le k<m),\qquad
K_m=\frac{L_{\rm unc}}{L_{\rm tree}}.}
\end{equation}
\end{theorem}
\begin{proof}
By Chaiken's all-minors matrix-tree theorem and the Schur-complement formula, minors of $\MR$ are expressed as weighted sums over spanning groves with the specified systems of boundary representatives~\cite{Chaiken,KW}. By Lemma~\ref{lem:noncrossing}, planarity leaves a single admissible partition for each term in $N_k$ and for $D_k$. For $r=m-k$, their signs agree:
\[
N_k=(-1)^{r(r+1)/2}\frac{\sum_{i\in A_k,j\in B_k}L_{\sigma_{k;i,j}}}{L_{\rm unc}},
\qquad
D_k=(-1)^{r(r+1)/2}\frac{L_{\rho_k}}{L_{\rm unc}}.
\]
For $k=m$, the determinant $D_m$ is a principal cofactor of $\MR$ and equals $L_{\rm tree}/L_{\rm unc}$. Substitution into~\eqref{eq:mainratio} yields~\eqref{eq:grove}.
\end{proof}

For example, when $n=3$ the unique Casimir is $K_1=L_{1|2|3}/L_{123}$; for $n=5$,
\[
K_1=\frac{L_{14|2|3|5}+L_{15|2|3|4}+L_{24|1|3|5}+L_{25|1|3|4}}
{L_{1245|3}},\qquad
K_2=\frac{L_{1|2|3|4|5}}{L_{12345}}.
\]

\section{An Even Number of Boundary Vertices}

In this section let $n=2m$ ($m\ge1$) and $d=n-1=2m-1$. Define the following fixed vectors with entries $0,\pm1$:
\begin{equation}\label{eq:evenvec}
\begin{aligned}
\tau_a&=(-1)^a\sum_{j=n-a+1}^{n}e_j,
&&1\le a\le m-1,\\
\tau_{m-1+k}&=(-1)^{k-1}\sum_{j=1}^{k}e_j,
&&1\le k\le m.
\end{aligned}
\end{equation}
\emph{These are fixed linear combinations of boundary potentials.} Define directly in terms of the entries of $\MR$
\begin{equation}\label{eq:Eeven}
\mathcal B_{ab}(\MR)=-\tau_a^T\MR\tau_b
=-\sum_{u,v=1}^{n}(\tau_a)_u(\MR)_{uv}(\tau_b)_v.
\end{equation}
Thus the entire construction below is given by polynomial expressions in the entries of a single response matrix $\MR$. Order the indices as follows:
\begin{equation}\label{eq:evenorder}
 m-1\prec\cdots\prec1\prec m\prec m+1\prec\cdots\prec2m-1.
\end{equation}
In accordance with the two groups of boundary coordinates, the first block is listed in reverse order and the second in increasing order. This fixes the Borel order for the RE bracket and hence the pairs of opposite corner minors used to construct semi-invariants. Let $\epsilon_{ab}$ be the signs associated with this order. Define the RE bracket in response-matrix coordinates by requiring
\begin{equation}\label{eq:evenbracket}
\begin{split}
\{\mathcal B_{ab}(\MR),\mathcal B_{cd}(\MR)\}
=\frac12\bigl(& (\epsilon_{ac}+\epsilon_{bd})
 \mathcal B_{ad}(\MR)\mathcal B_{bc}(\MR)\\
 &+(\epsilon_{ad}+\epsilon_{bc})
 \mathcal B_{ac}(\MR)\mathcal B_{bd}(\MR)\bigr).
\end{split}
\end{equation}
Since $[\tau_1|\cdots|\tau_d|\one]$ is invertible, this uniquely defines a bracket on the independent entries of $\MR$.

For $1\le j\le d$, set
\begin{equation}\label{eq:evenDelta}
\iota=(m-1,m-2,\ldots,1,m,m+1,\ldots,2m-1),\qquad
\mathfrak D_j(\MR)=\det\bigl[\mathcal B_{\iota_a,\iota_b}(\MR)\bigr]_{\substack{1\le a\le j\\d-j+1\le b\le d}},
\quad \mathfrak D_0(\MR)=1.
\end{equation}
The order $\iota$ matters: the minors are taken with respect to the chosen Borel order of indices. Notice that definitions~\eqref{eq:Eeven}--\eqref{eq:evenDelta} involve no symplectic matrix and no corner minors of a symplectic representation.

\begin{theorem}[Casimirs in the even case]\label{thm:even}
On the space $\{\MR=\MR^T:\MR\one=0\}$ with $n=2m$, formula~\eqref{eq:evenbracket} defines a Poisson structure. One can choose its $m$ functionally independent rational Casimirs as
\begin{equation}\label{eq:evenCas}
\boxed{\begin{gathered}
\mathcal C_k(\MR)=\frac{\mathfrak D_k(\MR)}
{\mathfrak D_{2m-1-k}(\MR)},\qquad 1\le k<m,\\[2pt]
\mathcal C_m(\MR)=(-1)^{n-1}\mathfrak D_{n-1}(\MR)
=\det(\MR)_{[1,n-1],[1,n-1]}.
\end{gathered}}
\end{equation}
In particular, the last central function is also expressed solely through the response matrix. The generic rank of the bracket is
\begin{equation}\label{eq:rankeven}
 \boxed{\qquad\operatorname{rank}\pi=2m(m-1),\qquad
 \operatorname{corank}\pi=m.\qquad}
\end{equation}
\end{theorem}
\begin{proof}
The bracket is Poisson by Proposition~\ref{prop:re}, since $M_R\mapsto\mathcal B(M_R)$ is a linear isomorphism. It remains to establish centrality, independence, and the rank formula.

\emph{Semi-invariance of the minors.}
After simultaneously permuting rows and columns according to~\eqref{eq:evenorder}, denote the resulting symmetric matrix by $S=(s_{ab})$. Set $\Delta_j=\det S_{[1,j],[d-j+1,d]}$ and $r_j=\min(j,d-j)$. Applying the Leibniz rule to the determinant and using the coordinate bracket~\eqref{eq:cong}, we obtain
\begin{equation}\label{eq:semiweight}
\{s_{ab},\Delta_j\}
=\frac12\bigl(h_a^{(j)}+h_b^{(j)}\bigr)s_{ab}\Delta_j,
\quad h_a^{(j)}=
\begin{cases}
 1,&a\le r_j,\\ 0,&r_j<a\le d-r_j,\\ -1,&a>d-r_j.
\end{cases}
\end{equation}
For clarity, the cancellation works as follows. In differentiating the determinant with respect to its entries, terms replacing a row by another row of the same selected set, or a column by another column of that set, vanish by alternation of the determinant. In the remaining terms, the contributions involving $\epsilon_{ac}+\epsilon_{bd}$ and $\epsilon_{ad}+\epsilon_{bc}$ combine into weights of the outermost $r_j$ rows and columns, giving~\eqref{eq:semiweight}. Since $r_j=r_{d-j}$, the ratio $\Delta_j/\Delta_{d-j}$ is a Casimir. For $j=d$, the weight vanishes, and $\det S$ is also central.

\emph{Independence.}
Consider the family of symmetric matrices supported on the antidiagonal:
\[
 s_{a,d+1-a}=z_{\min(a,d+1-a)},\qquad
 z_1\cdots z_m\ne0,
\]
with all other entries set to zero. Then
\begin{equation}\label{eq:anti-values}
\Delta_j=(-1)^{j(j-1)/2}
\prod_{a=1}^{j}z_{\min(a,d+1-a)}.
\end{equation}
For $1\le k<m$, the logarithms of the ratios $\Delta_k/\Delta_{d-k}$ form a nonsingular triangular system of linear combinations of $\log z_2,\ldots,\log z_m$, while $\log\det S$ additionally contains $2\log z_1$. Hence the $m$ Casimirs are independent on a dense open set.

\emph{Generic rank.}
At the same antidiagonal point, formula~\eqref{eq:cong} shows that the bracket of two independent coordinates $s_{ab}$ and $s_{cd}$ can be nonzero only if $\{c,d\}=\{d+1-a,d+1-b\}$. If the unordered pair $\{a,b\}$ differs from its reflection, the corresponding coefficient is nonzero: it is the product $z_{\min(a,d+1-a)}z_{\min(b,d+1-b)}$ times a nonzero numerical factor (doubled for $a=b$). Thus the Poisson matrix decomposes into nondegenerate skew-symmetric $2\times2$ blocks and $m$ zero blocks corresponding to $\{i,d+1-i\}$ ($1\le i<m$) and $\{m,m\}$. Its rank equals $\dim\Sym_d-m=d(d+1)/2-m=2m(m-1)$. The existence of $m$ independent Casimirs gives the same upper bound for the generic rank, proving equality on a dense open set.

\emph{The last function.}
The step-function form of the vectors~\eqref{eq:evenvec} implies $|\det[\tau_1|\cdots|\tau_d|\one]|=1$. By the matrix-tree theorem (or the adjugate identity for $M_R\one=0$),
\[
 \det\mathcal B=(-1)^d\det(M_R)_{\widehat n,\widehat n}.
\]
Since $d=n-1$ is odd, this gives the second line of~\eqref{eq:evenCas}, expressed entirely in the entries of $M_R$.
\end{proof}

\begin{remark}
For the response matrix of a connected network, the matrix-tree theorem further gives $\mathcal C_m=L_{\rm tree}/L_{\rm unc}$. The functions~\eqref{eq:evenCas} are constructed directly from the response matrix. 
\end{remark}

\phantomsection
\addcontentsline{toc}{section}{Conclusion}
\section*{Conclusion}
For an odd number of boundary vertices, the Sklyanin bracket on the symplectic group of boundary-measurement matrices coincides exactly with the RE bracket on the space of electrical response matrices. Rational Casimirs have simultaneous interpretations in terms of group minors, response-matrix determinants, and grove generating functions. The last interpretation, in particular, provides a criterion for the naturality of the Poisson brackets considered here. For an even number of boundary vertices, the RE bracket and its center are defined directly from $\MR$. Although no symplectic-group realization of the same kind is available, we hope for a description in terms of electrical Lie algebras and groups relevant to boundary-measurement matrices in both parity cases. 

We also expect that the structures found here may admit quantization. This would be of interest both for developing an electrical counterpart of quantum cluster algebra theory and for exploring possible physical applications of the theory of electrical varieties.

\section*{Acknowledgments}
The work of D.~V.~Talalaev was carried out within the development program of the regional research and education center of Demidov Yaroslavl State University, with financial support from the Ministry of Science and Higher Education of the Russian Federation (federal subsidy agreement No.~075-02-2026-1331). The work of E.~G.~Markina and D.~V.~Talalaev was partially supported by the Basis Foundation under the ``Mathematics Leader'' grant No.~25-7-1-4-1.

\section*{Use of Generative Artificial Intelligence}
ChatGPT was used to discuss mathematical arguments, assist with symbolic computations, and prepare the \LaTeX{} source. The authors take full responsibility for the final text, proofs, and references.


\begin{thebibliography}{99}
\fontsize{9}{10.8}\selectfont
\setlength{\itemsep}{-0.6pt}
\bibitem{GT} V.~Gorbounov, D.~Talalaev. Electrical varieties as vertex integrable statistical models. J. Phys. A: Math. Theor. \textbf{53} (2020), 454001. \url{https://arxiv.org/abs/1905.03522}.
\bibitem{LamPylyavskyy} T.~Lam, P.~Pylyavskyy. Electrical networks and Lie theory. Algebra Number Theory \textbf{9} (2015), 1381--1418. \url{https://arxiv.org/abs/1103.3475}.
\bibitem{GK} V.~Gorbounov, A.~Kazakov. Positivity in electrical networks, Grassmannians and symplectic groups. arXiv:2611.15043v3 (2026). \url{https://arxiv.org/abs/2611.15043v3}.
\bibitem{Survey} B.~Bychkov, A.~Kazakov, D.~Talalaev. Modern theory of electrical networks: from the matrix-tree theorem to cluster varieties (in Russian). Russian Math. Surveys \textbf{81} (2026), No.~1. \url{https://www.mathnet.ru/eng/rm10269}.
\bibitem{KZ} M.~Kogan, A.~Zelevinsky. On symplectic leaves and integrable systems in standard complex semisimple Poisson--Lie groups. Int. Math. Res. Not. 2002 (32), 1685--1702. \url{https://arxiv.org/abs/math/0203069}.
\bibitem{Chaiken} S.~Chaiken. A combinatorial proof of the all minors matrix tree theorem. SIAM J. Algebraic Discrete Methods \textbf{3} (1982), 319--329.
\bibitem{KW} R.~Kenyon, D.~B.~Wilson. Boundary partitions in trees and dimers. Trans. Amer. Math. Soc. \textbf{363} (2011), 1325--1364. \url{https://arxiv.org/abs/math/0608422}.
\bibitem{ChekhovMazzocco} L.~Chekhov, M.~Mazzocco. On a Poisson homogeneous space of bilinear forms with a Poisson--Lie action. Russian Math. Surveys \textbf{72} (2017), 1109--1156.
\bibitem{GSV} M.\ Gekhtman, M.\ Shapiro, A.\ Vainshtein.
Poisson geometry of directed networks in a disk.
Selecta Math. (N.S.) \textbf{15} (2009), 61--103.
\url{https://arxiv.org/abs/0805.3541}.
\bibitem{Izosimov} A.\ Izosimov.
Planar networks and simple Lie groups beyond type A.
Adv. Math. \textbf{480} (2025), 110482.
\url{https://arxiv.org/abs/2308.13975}.
\bibitem{GoncharovKenyon} A.B.\ Goncharov, R.\ Kenyon.
Dimers and cluster integrable systems.
Ann. Sci. Éc. Norm. Supér. \textbf{46} (2013), 747--813.
\url{https://arxiv.org/abs/1107.5588}.
\bibitem{George} T.\ George.
Spectra of biperiodic planar networks. arXiv:1901.06353 (2019).
\url{https://arxiv.org/abs/1901.06353}.
\bibitem{BGK} B.\ Bychkov, L.\ Guterman, A.\ Kazakov.
Electrical networks, Grassmannians, and cluster algebras.
arXiv:2607.09975 (2026).
\url{https://arxiv.org/abs/2607.09975}.
\end{thebibliography}
\end{document}